\documentclass[a4paper,11pt,leqno]{article}
\usepackage[T1]{fontenc}
\usepackage[utf8]{inputenc}
\usepackage{lmodern}
\usepackage[hmargin=2.6cm,textheight=23cm]{geometry}
\usepackage{amsmath,amssymb,amsthm}
\usepackage{microtype}
\usepackage{tikz}
\usepackage[font=small,margin=6mm,skip=5pt]{caption}
\usepackage[bookmarksnumbered=false,hidelinks]{hyperref}
\hypersetup{pdftitle={A pointwise lower bound for one-arm probabilities in critical Bernoulli percolation}}
\newif\ifmarkchanges
\markchangestrue
\ifmarkchanges
  \definecolor{revision}{RGB}{191,21,28}
  \definecolor{rewriting}{RGB}{0,51,204}
\else
  \colorlet{revision}{black}
  \colorlet{rewriting}{black}
\fi

\numberwithin{equation}{section}
\newtheorem{theorem}{Theorem}[section]
\newtheorem{lemma}[theorem]{Lemma}
\newtheorem{proposition}[theorem]{Proposition}
\newtheorem{corollary}[theorem]{Corollary}
\theoremstyle{definition}
\newtheorem{remark}[theorem]{Remark}

\newcommand{\Z}{\mathbb Z}
\newcommand{\PP}{\mathbb P}
\newcommand{\EE}{\mathbb E}
\newcommand{\LL}{\mathbb L}
\newcommand{\cE}{\mathcal E}
\newcommand{\cN}{\mathcal N}
\newcommand{\cB}{\mathcal B}
\newcommand{\lra}{\longleftrightarrow}
\newcommand{\gx}{\widehat\gamma_x}
\newcommand{\mail}[1]{\href{mailto:#1}{\texttt{#1}}}

\begin{document}
\thispagestyle{empty}
\vspace*{16.4mm}
\begin{center}
{\large\bfseries A POINTWISE LOWER BOUND FOR ONE-ARM PROBABILITIES\\[3pt]
IN CRITICAL BERNOULLI PERCOLATION\par}
\vspace{13mm}
Huankun Guo, Xinyi Li and Yinfei Zeng\par
\vspace{13.8mm}
\textbf{Abstract}
\end{center}
\vspace{1.4mm}

\noindent We consider nearest-neighbor Bernoulli bond percolation on $\Z^d$, $d\ge 2$, and
investigate the probability that at criticality the origin is linked by an open path to distance
$R$. We show that for all $R\ge 1$ this one-arm probability is at least $c\,R^{-d/3}$, with $c$ a
positive constant depending only on $d$. When $d\ge 3$, the exponent $d/3$ was previously known to
bound the one-arm exponent in the sense of a lower limit, as a consequence of the mean-field bound
of Aizenman and Barsky and of the hyperscaling inequality of Borgs, Chayes, Kesten and Spencer. Our proof is elementary and relies on a weighted counting argument, together with an inverse moment
estimate for the minimal number of boxes visited by an open path. In dimension six, our lower bound
has the predicted power $R^{-2}$.
In addition, we also show that for all $d\ge 2$ the ratio of the one-arm probability to $R^{-d/3}$ tends to infinity and improve our lower bound by a factor $(\log R)^{\alpha}$, for any $\alpha<1/9$, on a set of scales of logarithmic density one. 

\vfill
{\small
\noindent\rule{4cm}{.4pt}\par
\noindent Huankun Guo: School of Mathematical Sciences, Peking University.
\mail{mikaguo@stu.pku.edu.cn}\par
\noindent Xinyi Li: Beijing International Center for Mathematical Research, Peking
University.\\[4pt]
\hspace*{\parindent}\mail{xinyili@bicmr.pku.edu.cn}\par
\noindent Yinfei Zeng: School of Mathematical Sciences, Peking University.
\mail{zyf123456@stu.pku.edu.cn}\par}
\clearpage

\section{Introduction}\label{sec:intro}

Bernoulli percolation was introduced by Broadbent and Hammersley in \cite{BroaHamm57} as a model
for the spread of a fluid through a random medium. Much has been understood since then about the
model away from criticality, see for instance \cite{Grim99}, but its behavior at the critical value
remains largely elusive in intermediate dimensions. In this article we consider nearest-neighbor
Bernoulli bond percolation on $\Z^d$, $d\ge 2$, and investigate the probability that at criticality
the origin is linked by an open path to distance $R$. We show that for every $R\ge 1$ this one-arm
probability is at least $c\,R^{-d/3}$, where $c$ is a positive constant that only depends on $d$.
When $d\ge 3$, the exponent $d/3$ is not new in this context. It comes out of the combination of a
mean-field bound of Aizenman and Barsky \cite{AizeBars87} with a hyperscaling inequality of Borgs,
Chayes, Kesten and Spencer \cite{BorgChayKestSpen99}, but this combination provides no information
on a given scale $R$. Our approach is different, and quite short. In essence, we use a weighted
version of the classical counting argument for the lower bound $cR^{-(d-1)/2}$, which goes back to
Kesten \cite{Kest87} in dimension two and is discussed by Grimmett, Holroyd and Kozma
\cite{GrimHolrKozm14} in general dimensions. This weighting yields an extra factor of the one-arm
probability. A second argument, based on gluing independent configurations and counting contacts across scales, yields a further logarithmic improvement of this lower bound at most scales.

We now describe the model and our results in a more precise fashion. We consider $\Z^d$, $d\ge 2$,
endowed with its nearest-neighbor edges. For $p\in[0,1]$ we let $\PP_p$ stand for the probability
under which the edges are independently open with probability $p$ and closed with probability
$1-p$, and we write $\EE_p$ for the corresponding expectation. Given $U,V\subseteq\Z^d$, we denote
by $\{U\lra V\}$ the event that some open path links $U$ and $V$, and simply write $x$ in place of
$\{x\}$ when $U$ or $V$ is a singleton. The percolation function and the critical value are
\begin{equation}\label{eq:0.1}
 \theta(p)=\PP_p[0\lra\infty],\ p\in[0,1],\quad\hbox{and}\quad
 p_c=\inf\{p\in[0,1]:\theta(p)>0\},
\end{equation}
and it is well-known that $0<p_c<1$, see Theorem~1.10 of \cite{Grim99}. For $x\in\Z^d$ and $s\ge 0$
integer, we write
\begin{equation}\label{eq:0.2}
 B(x,s)=\{y\in\Z^d:|y-x|_\infty\le s\}\quad\hbox{and}\quad
 S(x,s)=\{y\in\Z^d:|y-x|_\infty=s\}
\end{equation}
for the closed ball and the sphere with center $x$ and radius $s$ in the supremum distance. The
main object of interest in this work is the probability
\begin{equation}\label{eq:0.3}
 \pi_p(r,R)=\PP_p[B(0,r)\lra S(0,R)],\quad\hbox{for integers $0\le r<R$},
\end{equation}
and, in the critical case, when $r=0$, the one-arm probability $\pi(R)=\pi_{p_c}(0,R)$, for $R\ge
1$.

The behavior of $\pi(R)$ for large $R$ has a long history. That $\pi(R)$ tends to zero means that
there is no percolation at criticality, i.e.\ that $\theta(p_c)=0$. This is known when $d=2$ by the
results of Harris \cite{Harr60} and Kesten \cite{Kest80}, and in high dimension by the work of Hara
and Slade \cite{HaraSlad90} based on the lace expansion, see also Fitzner and van der Hofstad
\cite{FitzHofs17}, where all dimensions $d\ge 11$ are covered. In the remaining dimensions $3\le
d\le 10$ this was a long-standing conjecture. It was reduced by Kozma and Nitzan \cite{KozmNitz24}
to a correlation inequality on finite graphs, and this inequality has only been established in 2026
with the help of AI systems, first in a formalization in Lean by Leder \cite{Lede26}, and then in
the manuscripts \cite{ChatClau26} and \cite{Open26}. We refer to Blanc-Renaudie \cite{Blan26},
Gouéré \cite{Goue26}, Jiang, Lang and Sun \cite{JianLangSun26}, Jorritsma \cite{Jorr26}, and Wu and
Yang \cite{WY26} for later proofs and expositions. Even more recently, Feng has shown in
\cite{Feng26} that when $d\ge 3$, one has $\pi(R)\le c\,R^{-\alpha}$ for all $R\ge 1$, with some
$\alpha>0$ depending on $d$.

The precise order of magnitude of $\pi(R)$ is only known in special cases. When $d=2$, for critical
site percolation on the triangular lattice, Lawler, Schramm and Werner \cite{LawlSchrWern02},
building on the work of Smirnov \cite{Smir01}, have shown that the one-arm probability behaves as
$R^{-5/48+o(1)}$. At the other end, in high dimension, Kozma and Nachmias \cite{KozmNach11} have
proved that $\pi(R)$ is of order $R^{-2}$. This applies to the nearest-neighbor model when $d\ge
11$, thanks to \cite{FitzHofs17}, and to sufficiently spread-out models when $d>6$, see also
\cite{EngeGarbPaniSeve25} for a recent and different proof and \cite{Grah26} for partial progress
in $d=10$. The special role of dimension six as the critical dimension was brought to light by
Toulouse \cite{Toul74}.

In this article we are concerned with lower bounds on $\pi(R)$ that hold in all dimensions. Two
lines of approach have been followed so far. The first one counts points on a surface. When a path
crosses a thick annulus, it meets a given sphere in between, and the point where this happens is
the origin of two disjoint arms. By the BK inequality, this leads to the lower bound
\begin{equation}\label{eq:0.4}
 \pi(R)\ge c\,R^{-(d-1)/2},\quad\hbox{for all $R\ge 1$}.
\end{equation}
When $d=2$ the argument goes back to Kesten, see Section~5 of \cite{Kest87}. The general case is
mentioned by Grimmett, Holroyd and Kozma below (4.5) of \cite{GrimHolrKozm14}, and, as pointed out
in Section~5 of \cite{Feng26}, it can also be deduced from an early observation of Hammersley
\cite{Hamm57}.

The second line of approach relates the one-arm probability to the volume of the critical clusters.
Informally, let $\eta_1$ stand for the one-arm exponent, so that $\pi(R)$ behaves as $R^{-\eta_1}$,
and let $\delta$ be the exponent such that, at criticality, the probability that the cluster of the
origin contains at least $n$ points behaves as $n^{-1/\delta}$. Aizenman and Barsky proved in
\cite{AizeBars87} the mean-field bound $\delta\ge 2$. In the same year, Chayes and Chayes
\cite{ChayChay87} and Tasaki \cite{Tasa87} derived inequalities between critical exponents that
involve the dimension, and the results of \cite{ChayChay87} imply that the critical exponents
cannot all take their mean-field values when $d<6$. Later, Borgs, Chayes, Kesten and Spencer
\cite{BorgChayKestSpen99} investigated the validity of the hyperscaling relations. Their inequality
$\eta_1\le d/(1+\delta)$ combined with $\delta\ge 2$ yields that $\eta_1\le d/3$. As a matter of
fact, without assuming the existence of critical exponents, one has
\begin{equation}\label{eq:0.5}
 \liminf_{R\to\infty}-\frac{\log\pi(R)}{\log R}\le\frac d3,\quad\hbox{when $d\ge 3$},
\end{equation}
see Remark~1.3 of Dewan and Muirhead \cite{DewaMuir23}. When $d=2$ better bounds are available:
$\eta_1\le 1/3$ for self-dual models, an observation of van den Berg reported in \cite{Kest87}, and
$\eta_1\le 1/6$ for bond percolation on $\Z^2$, see \cite{DumiManoTass21}. The article
\cite{DewaMuir23} contains a novel approach to such bounds, based on exploration and relative
entropy, which applies to a broad class of dependent percolation models. However, as explained in
Remark~1.5 of \cite{DewaMuir23}, neither this approach nor the one mentioned above provides a lower
bound on $\pi(R)$ valid for every $R$. Both arguments proceed by contradiction, and \eqref{eq:0.5}
leaves open the possibility of exceptional scales $R$ for which $\pi(R)$ is much smaller than
$R^{-d/3}$.

Our main result rules out such exceptional scales.

\begin{theorem}\label{thm:lower}
$(d\ge 2)$

\noindent There exists a constant $c_0>0$ depending only on $d$ such that
\begin{equation}\label{eq:0.6}
 \pi_{p_c}(r,R)\ge c_0\Big(\frac{r+1}{R}\Big)^{d/3},\quad\text{for all integers $0\le r<R$}.
\end{equation}
In particular, one has
\begin{equation}\label{eq:0.7}
 \pi(R)\ge c_0\,R^{-d/3},\quad\text{for all $R\ge 1$}.
\end{equation}
\end{theorem}

Several comments are in order. First, in place of \eqref{eq:0.5} one now finds that
\begin{equation}\label{eq:0.8}
 -\frac{\log\pi(R)}{\log R}\le\frac d3+\frac{c}{\log R},\quad\hbox{for all $R\ge 2$},
\end{equation}
so that the lower limit in \eqref{eq:0.5} can be replaced by an upper limit. Second, the bound
\eqref{eq:0.7} improves on \eqref{eq:0.4} when $d\ge 4$, has the same power when $d=3$, and is
weaker when $d=2$.

Third, dimension six plays a special role: in this case the exponent in \eqref{eq:0.7} agrees for
the first time with the mean-field value $2$, and agrees with the predicted power-law exponent, see
Remark~1.3 of \cite{DewaMuir23}. When $d>6$, on the other hand, \eqref{eq:0.7} falls short of the
expected behavior. It is instructive in this respect to compare the situation with that of the
critical level-set percolation of the Gaussian free field (GFF) on the metric graph of $\Z^d$. For this
strongly correlated model, the results of Ding and Wirth \cite{DingWirt20}, Drewitz, Prévost and
Rodriguez \cite{DrewPrevRodr25}, and Cai and Ding \cite{CaiDing25}, \cite{CaiDing24}, show that the
one-arm probability is of order $R^{-(d/2-1)}$ when $3\le d\le 5$, behaves as $R^{-2+o(1)}$ when
$d=6$ (which has recently been sharpened by Gao \cite{Gao26} to $R^{-2}(\log R)^{1/2}$, up to
multiplicative constants), and is of order $R^{-2}$ when $d>6$. One can note that $\frac d2-1<\frac
d3$ precisely when $d<6$.

Let us now give some idea of the proof of Theorem~\ref{thm:lower}. For integers $0\le r<R$ we
consider the event
\begin{equation}\label{eq:0.9}
 H_R=\{B(0,R)\lra S(0,100R)\},
\end{equation}
and tile $\Z^d$ by boxes $B_x$ of radius $r$, with $x$ running over $\LL=(2r+1)\Z^d$. When $H_R$
occurs, we consider a simple open path from $B(0,R)$ to $S(0,100R)$, and look at its middle part,
between $S(0,20R)$ and $S(0,50R)$. If this middle part visits $k$ boxes, we attribute the mass
$1/k$ to each one of them, so that the total mass equals one. Now, each such box $B_x$ is the
origin of two disjoint arms reaching $S(x,10R)$, and one of them does not leave the middle part. In
particular, it visits at most $k$ boxes. If $\cN_x(10R)$ stands for the minimal number of boxes
visited by an open path from $B_x$ to $S(x,10R)$ (and is infinite when there is no such path), a
tactful use of the weighted BK inequality then leads to
\begin{equation}\label{eq:0.10}
 \PP_p[H_R]\le c\,\Big(\frac{R}{r+1}\Big)^d\,\pi_p(r,R)\,\EE_p\Big[\frac{1}{\cN_0(10R)}\Big].
\end{equation}
The heart of the matter is the bound on the inverse moment
\begin{equation}\label{eq:0.11}
 \EE_p\Big[\frac{1}{\cN_0(10R)}\Big]\le\pi_p(r,R)^2,
\end{equation}
which embodies the following trade-off. Among the open paths from $B_0$ to $S(0,R)$, we choose one
that visits the smallest number of boxes, say $k$. On the one hand, $\cN_0(10R)$ is then at least
$k$. On the other hand, consider an open path from $B_0$ to $S(0,10R)$. At its last visit to the
union of these $k$ boxes, it lies in some $B_y$, from which it reaches $S(y,R)$ without using any
edge of the chosen path. Conditionally on the chosen path, the probability of such a connection is
at most $k\pi_p(r,R)$, by the Harris--FKG inequality and a union bound. The two occurrences of $k$
cancel out. Combining \eqref{eq:0.10} and \eqref{eq:0.11}, we find that for all $p\in[0,1]$ and
$0\le r<R$,
\begin{equation}\label{eq:0.12}
 \PP_p[H_R]\le c\,\Big(\frac{R}{r+1}\Big)^d\,\pi_p(r,R)^3 .
\end{equation}
The critical value only enters the proof through the classical fact that $\PP_{p_c}[H_R]$ is
bounded away from zero, uniformly in $R$, and Theorem~\ref{thm:lower} follows. Let us point out
that the argument in fact bounds the expected maximal number of crossings that do not visit a
common box, see Theorem~\ref{thm:crossings}.

Our second main result shows that the lower bound \eqref{eq:0.7} does not capture the correct
order of magnitude of $\pi(R)$, in any dimension $d\ge 2$. Recall that a set $E\subseteq\mathbb N$ has logarithmic density one if
\begin{equation}
    \lim_{M\to\infty}\frac{1}{\log M}\sum_{R<M,R\in E}\frac 1 R=1.
\end{equation}

\begin{theorem}\label{thm:divergence}
$(d\ge 2)$

\noindent One has
\begin{equation}\label{eq:0.13}
  \lim_{R\to\infty} R^{d/3}\,\pi(R)=\infty .
\end{equation}
Moreover, for every $\alpha\in(0,1/9)$,
\begin{equation}\label{eq:0.14}
    \pi(R)\ge R^{-d/3}(\log R)^{\alpha}
\end{equation}
on a set of integers $R$ of logarithmic density one. 
\end{theorem}

The main interest of Theorem~\ref{thm:divergence} lies in the dimensions three and six. In dimension three, the bounds \eqref{eq:0.4} and \eqref{eq:0.7} have the same power, and \eqref{eq:0.13} provides a strict improvement over the classical lower bound of order $R^{-1}$. In dimension six, the power in \eqref{eq:0.7} agrees with the mean-field exponent, but \eqref{eq:0.14} confirms the presence of logarithmic corrections. We believe that a refinement of our argument should even yield $\pi(R)\geq R^{-2}(\log R)^{1/3+o(1)}$ along a diverging sequence of scales. For comparison,
the predicted behaviour is
\begin{equation}
    \pi(R)=R^{-2}(\log R)^{11/21+o(1)},
\end{equation}
as suggested by the renormalization group predictions
of Essam, Gaunt and Guttmann \cite{EGG78}
combined with standard scaling heuristics;
see also \cite[(III.1.1)--(III.1.2)]{Hut25}. One can also compare with 6D metric
graph GFF mentioned above, where a factor $(\log R)^{1/2}$ is present (see \cite{Gao26}).

Recall that \eqref{eq:0.4} comes from counting points with two long arms on a sphere. The exponent $d/3$ in \eqref{eq:0.7} naturally suggests counting points with three long arms in a ball. Now, each point in the middle part of a simple open crossing of an annulus is already the origin of two such arms. The idea behind the proof of Theorem~\ref{thm:divergence} is to look for the third in an independent configuration.

To this end, we glue together two independent configurations $\omega^1$ and $\omega^2$ at criticality as follows (see also Carpenter and Werner \cite[proof of Lemma 12]{CarpWern25}). We explore in $\omega^2$ the clusters that meet the outer sphere of the annulus and take the states of the unexplored edges from $\omega^1$. The configuration obtained in this fashion preserves the law $\mathbb P_{p_c}$. Wherever the middle part of a crossing in $\omega^1$ meets one of the explored clusters, the connection to the outer sphere in $\omega^2$ provides the third arm; see Fig.~\ref{fig:contact}. We call a point with two disjoint arms in $\omega^1$ and one in $\omega^2$, all reaching distance $2N$, a \emph{contact}.

By independence and the BK inequality, the expected number of contacts in $B(0,N)$ is at most $cN^d\pi(N)^3$. To recover \eqref{eq:0.7}, it suffices to show that the probability of finding at least one contact is uniformly positive. The gain in \eqref{eq:0.13} comes from the fact that contacts tend to occur in groups.

Suppose now, by contradiction, that $N^{d/3}\pi(N)\le A$ along an infinite sequence. We first show that the probability of finding a contact in $B(0,N)$ is uniformly positive along this sequence. The point is that in the absence of contacts, the two families of disjoint crossings can be combined into a single family of disjoint crossings of a slightly narrower annulus. If contacts were too rare, repeating this argument in $J$ successively narrower annuli would yield a gain of order $2^J$, whereas Theorem~\ref{thm:crossings} allows at most $cA^3J^d$ disjoint crossings in expectation.

We then look at the same set of contacts at successively smaller scales. For $s\ll N$ in the above sequence, we count the boxes of side $s$ that contain a contact. For each box, we condition on both configurations outside a suitable enlargement of the box. With the help of Lemma~\ref{lem:remote} and the lower bound just obtained, we show that a positive fraction of the expected count comes from boxes for which the conditional probability of a contact is uniformly positive. On the other hand, any given subbox of side $s'\ll s$ contains a contact with conditional probability at most $A^3(s'/s)^d$. Thus, there is still a good chance of finding a contact in the rest of the box, and by the Harris–FKG inequality this chance can only increase if we are told that the subbox itself contains a contact. In this way, we gain a fixed amount in the expected count at each refinement. As the number of scales at our disposal tends to infinity with $N$, this contradicts the uniform bound on the expected number of contacts. By keeping track of the dependence on $A$, we obtain a quantitative bound on the number of dyadic scales at which $R^{d/3}\pi(R)\le A$, which in turn yields the logarithmic improvement in \eqref{eq:0.14}.

We will now describe the organization of this article. In Section~1 we introduce further notation,
and recall the correlation inequalities. We also recall the lower bound on critical crossing
probabilities in Lemma~\ref{lem:annulus}, and the argument leading to \eqref{eq:0.4} in
Proposition~\ref{prop:surface}. Section~2 is devoted to the proof of the bound \eqref{eq:0.11} on
the inverse moment, see Proposition~\ref{prop:moment}. In Section~3 we prove the bound on the
expected number of disjoint crossings in Theorem~\ref{thm:crossings}, and complete the proof of
Theorem~\ref{thm:lower}. We also explain in Remark~\ref{rem:surface} how the cubic bound
\eqref{eq:0.12} improves on the count of points on a surface that leads to \eqref{eq:0.4}.
Section~\ref{sec:four} is devoted to the proof of Theorem~\ref{thm:divergence}. The two main steps
correspond to Lemma~\ref{lem:coupling}, where we glue two independent configurations, and to
Lemma~\ref{lem:refine}, where we compare the contacts at two different scales. We also
obtain a logarithmic improvement of \eqref{eq:0.7} at most scales for $d\ge 2$.

Finally, let us state our convention concerning constants. Throughout the article we denote by
$c,c'$ positive constants changing from place to place that only depend on $d$. The constant $c_0$
is the one that appears in Theorem~\ref{thm:lower}. The dependence of constants on additional
parameters appears in the notation.
As for the numbered constants $c_1,c_2,\ldots$, they are positive, only depend on $d$ as well, and
refer to the value corresponding to their first appearance in the text.

\medskip
\noindent\textbf{Acknowledgements.} H.G. is supported by NSFC (No.~1013126B). X.L. and Y.Z. are
supported by Beijing Natural Science Foundation (JQ26001), the National Key R\&D Program of China
(No.~2021YFA1002700) and NSFC (No.~12631006).

\medskip
\noindent\textbf{Statement on the use of AI.} Commercial large language models were used in the
preparation of this paper, including in the exploration of mathematical arguments and the editing
of the manuscript. Much of the authors' work consists of deciphering the proof, distilling its key
ideas, and reconstructing the argument around them. The authors take full responsibility for the
contents of this paper.

\section{Notation and some useful facts}\label{sec:one}

In this section we introduce further notation and collect some facts concerning Bernoulli
percolation that will be used throughout the article. In particular, Lemma~\ref{lem:annulus}
contains a uniform lower bound on the probability at criticality of crossing annuli with a fixed
ratio of radii, and Proposition~\ref{prop:surface} recalls the argument that leads to
\eqref{eq:0.4}. We tacitly assume that $d\ge 2$ throughout.

We begin with some notation. We let $|\cdot|_1$ and $|\cdot|_\infty$ respectively stand for the
$\ell^1$-norm and the supremum norm on $\mathbb R^d$, and $|K|$ for the cardinality of a finite set
$K$. We denote by $\cE$ the set of nearest-neighbor edges of $\Z^d$, and view $\PP_p$ as the
product measure on $\{0,1\}^{\cE}$ for which each coordinate equals $1$ (i.e.\ the corresponding
edge is open) with probability $p$. An event is said to be increasing when it is preserved under
the opening of additional edges, and decreasing when its complement is increasing.

By path we mean a finite sequence $\gamma=(x_0,\ldots,x_k)$, $k\ge 0$, in $\Z^d$, with
$|x_i-x_{i-1}|_1=1$ for $1\le i\le k$. We say that $\gamma$ is simple when the $x_i$, $0\le i\le
k$, are pairwise distinct. We routinely identify $\gamma$ with the set of points that it visits,
and we write $\cE(\gamma)\subseteq\cE$ for the set of edges that it crosses. The path is open when
all edges in $\cE(\gamma)$ are open. If $x_0\in B(x,s-1)$, we say that $\gamma$ is a path to
$S(x,s)$ \emph{stopped at} $S(x,s)$, when $x_k$ is the only point of $\gamma$ in $S(x,s)$. Since
$|\cdot|_\infty$ varies by at most one unit along each step of a path, such a $\gamma$ is contained
in $B(x,s)$. In particular, when $U\subseteq B(x,s-1)$, the event $\{U\lra S(x,s)\}$ only depends
on the finitely many edges between points of $B(x,s)$, and
\begin{equation}\label{eq:1.1}
 p\in[0,1]\mapsto \PP_p[U\lra S(x,s)]\ \hbox{is a non-decreasing polynomial function}.
\end{equation}
All events considered below depend on finitely many edges, except for $\{0\lra\infty\}$.

We now turn to the boxes that enter the main constructions of this article. Given an integer $r\ge
0$, we consider
\begin{equation}\label{eq:1.2}
 \LL=(2r+1)\,\Z^d,\quad\hbox{and the boxes $B_x=B(x,r)$, for $x\in\LL$}.
\end{equation}
The boxes $B_x$, $x\in\LL$, form a partition of $\Z^d$ that is invariant under the translations by
elements of $\LL$. When $r=0$, these boxes are simply the points of $\Z^d$. For a path $\gamma$ we
introduce
\begin{equation}\label{eq:1.3}
 \cB(\gamma)=\{x\in\LL:\gamma\cap B_x\ne\varnothing\}\quad\hbox{and}\quad\cN(\gamma)=|\cB(\gamma)|,
\end{equation}
that is, the set of (labels of) boxes visited by $\gamma$ and the number of these boxes. A box
visited several times is counted only once. Further, for integers $0\le r<R$, we set
\begin{equation}\label{eq:1.4}
 n=\frac{R}{r+1}\ (\ge 1),
\end{equation}
and note that $R/(2r+1)\le n$.

We recall the notation \eqref{eq:0.3}. The next lemma is the only place where the critical value
plays a role in the proof of Theorem~\ref{thm:lower}. The argument is classical, in the spirit of
Chapter~5 of Kesten \cite{Kest82}. We omit its proof.

\begin{lemma}\label{lem:annulus}
For every integer $b\ge 2$, there is a constant $c(b)>0$ such that
\begin{equation}\label{eq:1.5}
 \pi_{p_c}(s,bs)\ge c(b),\ \text{for all integers $s\ge 1$}.
\end{equation}
\end{lemma}

As a point of comparison, we now recall the argument of Section~5 of \cite{Kest87} that leads to
\eqref{eq:0.4}. We refer to \eqref{eq:0.9} for the notation $H_R$.

\begin{proposition}\label{prop:surface}
For all $p\in[0,1]$ and integers $0\le r<R$, one has (see \eqref{eq:1.4} for notation)
\begin{equation}\label{eq:1.6}
 \PP_p[H_R]\le c\,n^{d-1}\,\pi_p(r,R)^2.
\end{equation}
In particular, $\pi_{p_c}(r,R)\ge c'\,n^{-(d-1)/2}$.
\end{proposition}

\begin{proof}
On $H_R$ we consider a simple open path from $B(0,R)$ to $S(0,100R)$. It meets $S(0,10R)$ in some
point $v$, and we let $x\in\LL$ be such that $v\in B_x$. Then, $|x|_\infty$ lies between $9R$ and
$11R$, so that both end points of the path lie outside $B(x,R)$. As the path is simple, its two
pieces starting from $v$ cross disjoint sets of edges, and hence $\{B_x\lra S(x,R)\}\circ\{B_x\lra
S(x,R)\}$ ($F\circ G$ denotes the disjoint occurrence of two increasing events $F$ and $G$) occurs.
By the BK inequality and translation invariance, this event has probability at most $\pi_p(r,R)^2$.
Each of the $2d$ faces of $S(0,10R)$ meets at most $(2+20R/(2r+1))^{d-1}\le (22n)^{d-1}$ boxes
$B_x$, and \eqref{eq:1.6} follows. The last claim is now a consequence of Lemma~\ref{lem:annulus}
with $b=100$.
\end{proof}

\section{The inverse moment of the number of visited boxes}\label{sec:two}

In this section we consider the minimal number of boxes visited by an open path from $B_x$ to a
sphere centered at $x$, with $x\in\LL$. The main result is Proposition~\ref{prop:moment}, where we
bound its first inverse moment. The proof relies on the choice, among the open paths from $B_x$ to
$S(x,R)$, of a path that visits as few boxes as possible, and on Lemma~\ref{lem:path}, which shows
that conditioning on this choice does not favor increasing events that depend on the remaining
edges.

We consider integers $0\le r<R$ and recall the notation $\LL$, $B_x$, $\cB(\gamma)$, $\cN(\gamma)$
from \eqref{eq:1.2}, \eqref{eq:1.3}. For $x\in\LL$ and $s>r$ integer we denote by $\Gamma_x(s)$ the
finite collection of simple paths that start in $B_x$ and are stopped at $S(x,s)$. We introduce the
random variable
\begin{equation}\label{eq:2.1}
 \cN_x(s)=\inf\{\cN(\gamma):\gamma\in\Gamma_x(s)\ \hbox{and $\gamma$ is open}\},
\end{equation}
with the convention $\inf\varnothing=\infty$, as well as $1/\infty=0$. Thus,
\begin{equation}\label{eq:2.2}
 \{\cN_x(s)<\infty\}=\{B_x\lra S(x,s)\}.
\end{equation}
The following simple properties will be useful. First, opening more edges can only decrease
$\cN_x(s)$, so that
\begin{equation}\label{eq:2.3}
 \hbox{for each $t>0$, the event $\{1/\cN_x(s)\ge t\}$ is increasing}.
\end{equation}
Second, a path in $\Gamma_x(s')$ with $s'\ge s$ has an initial piece in $\Gamma_x(s)$, and hence
\begin{equation}\label{eq:2.4}
 \cN_x(s)\le\cN_x(s'),\quad\hbox{for $r<s\le s'$}.
\end{equation}
Third, since the translations by elements of $\LL$ preserve the collection of boxes,
\begin{equation}\label{eq:2.5}
 \hbox{the law of $\cN_x(s)$ under $\PP_p$ does not depend on $x\in\LL$}.
\end{equation}

For each $x\in\LL$ we now choose, once and for all, an enumeration of the finite collection
$\Gamma_x(R)$ along which $\cN(\cdot)$ is non-decreasing. On the event $\{B_x\lra S(x,R)\}$, we let
$\gx$ stand for the first path in this enumeration that is open. In particular,
\begin{equation}\label{eq:2.6}
 \cN(\gx)=\cN_x(R),\quad\hbox{on $\{B_x\lra S(x,R)\}$}.
\end{equation}
On the complement of this event we set $\gx=\varnothing$.

\begin{lemma}\label{lem:path}
Consider $p\in[0,1]$, $x\in\LL$, and $\gamma\in\Gamma_x(R)$ such that $\PP_p[\gx=\gamma]>0$. If $F$
is an increasing event that only depends on finitely many edges, all of them in
$\cE\setminus\cE(\gamma)$, then
\begin{equation}\label{eq:2.7}
 \PP_p[F\mid\gx=\gamma]\le\PP_p[F].
\end{equation}
\end{lemma}

\begin{proof}
When $\gamma$ is open, a path that comes before $\gamma$ in the enumeration of $\Gamma_x(R)$ fails
to be open if and only if it crosses a closed edge outside $\cE(\gamma)$. Thus, if $D_\gamma$
denotes the event that every path that comes before $\gamma$ in the enumeration crosses a closed
edge outside $\cE(\gamma)$, we find that
\begin{equation}\label{eq:2.8}
 \{\gx=\gamma\}=\{\gamma\hbox{ is open}\}\cap D_\gamma.
\end{equation}
The event $D_\gamma$ is decreasing and, just as $F$, it only depends on the edges in
$\cE\setminus\cE(\gamma)$. By independence and the Harris-FKG inequality, we obtain
\[
 \PP_p[F\mid\gx=\gamma]=\frac{\PP_p[F\cap D_\gamma]}{\PP_p[D_\gamma]}\le\PP_p[F].
\]
This proves \eqref{eq:2.7}.
\end{proof}

We are now ready to state and prove the main result of this section.

\begin{proposition}\label{prop:moment}
Consider $p\in[0,1]$, integers $0\le r<R$, and $x\in\LL$. If $\gamma\in\Gamma_x(R)$ satisfies
$\PP_p[\gx=\gamma]>0$, then
\begin{equation}\label{eq:2.9}
 \EE_p\Big[\frac1{\cN_x(10R)}\,\Big|\,\gx=\gamma\Big]\le\pi_p(r,R).
\end{equation}
Moreover, one has
\begin{equation}\label{eq:2.10}
 \EE_p\Big[\frac1{\cN_x(10R)}\Big]\le\pi_p(r,R)^2.
\end{equation}
\end{proposition}

\begin{proof}
We begin with the proof of \eqref{eq:2.9}. We write $k=\cN(\gamma)$ and $q=\pi_p(r,R)$ as
shorthand. By \eqref{eq:2.4} and \eqref{eq:2.6} we know that
\begin{equation}\label{eq:2.11}
 \cN_x(10R)\ge\cN_x(R)=k,\quad\hbox{on $\{\gx=\gamma\}$}.
\end{equation}
For $y\in\cB(\gamma)$ we now consider the event
\begin{equation}\label{eq:2.12}
 F_y=\{\hbox{there is an open path from $B_y$ to $S(y,R)$ crossing no edge of $\cE(\gamma)$}\}.
\end{equation}
We claim that
\begin{equation}\label{eq:2.13}
 \{\gx=\gamma\}\cap\{\cN_x(10R)<\infty\}\subseteq\bigcup_{y\in\cB(\gamma)}F_y .
\end{equation}
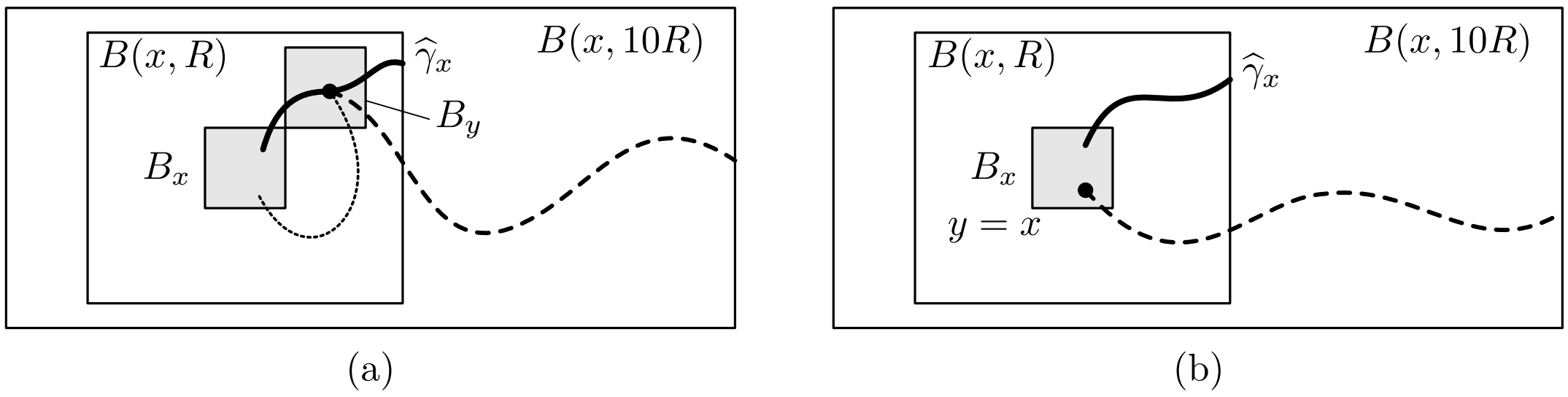
\begin{figure}[tbp]
\centering
\begin{tikzpicture}[x=1bp,y=-1bp,font=\small,line join=round,line cap=round,inner sep=0pt]
 \path[draw,line width=0.60bp] (7.56,1.27) rectangle (194.87,83.49);
 \path[draw,line width=0.60bp] (28.51,7.62) rectangle (109.47,77.15);
 \path[draw,line width=0.60bp,fill=black!10] (58.67,32.06) rectangle (79.31,52.70);
 \path[draw,line width=0.60bp,fill=black!10] (79.31,11.43) rectangle (99.95,32.06);
 \path[draw,line width=0.35bp] (116.30,29.84) -- (99.95,25.08);
 \path[draw,line width=1.49bp] (73.59,37.62)
    .. controls (77.72,22.70) and (86.13,22.86) .. (90.74,22.70)
    .. controls (100.42,21.74) and (102.80,13.49) .. (109.47,15.55);
 \path[draw,line width=0.70bp,dash pattern=on .69739bp off .99628bp] (72.64,49.68)
    .. controls (85.82,74.76) and (110.26,50.64) .. (90.74,22.70);
 \path[draw,line width=1.10bp,dash pattern=on 2.98883bp off 2.98883bp] (90.74,22.70)
    .. controls (112.17,29.52) and (113.76,70.48) .. (141.38,56.03)
    .. controls (158.84,47.46) and (170.43,23.97) .. (194.87,40.48);
 \path[fill=black!100] (90.74,22.70) circle (1.99bp);
 \path[draw,line width=0.60bp] (220.16,1.27) rectangle (407.47,83.49);
 \path[draw,line width=0.60bp] (241.11,7.62) rectangle (322.07,77.15);
 \path[draw,line width=0.60bp,fill=black!10] (271.27,32.06) rectangle (291.91,52.70);
 \path[draw,line width=1.49bp] (284.93,36.51)
    .. controls (295.09,13.81) and (305.88,32.22) .. (322.07,19.68);
 \path[draw,line width=1.10bp,dash pattern=on 2.98883bp off 2.98883bp] (284.93,48.10)
    .. controls (310.64,77.15) and (327.31,50.16) .. (346.20,49.05)
    .. controls (370.96,45.87) and (385.25,67.30) .. (407.47,53.81);
 \path[fill=black!100] (284.93,48.10) circle (1.99bp);
 \node at (48.90,42.50) {$B_x$};
 \node at (48.00,14.00) {$B(x,R)$};
 \node at (165.50,10.20) {$B(x,10R)$};
 \node at (124.00,29.90) {$B_y$};
 \node at (117.70,13.50) {$\gx$};
 \node at (101.20,94.50) {(a)};
 \node at (261.50,42.50) {$B_x$};
 \node at (261.00,14.00) {$B(x,R)$};
 \node at (378.00,10.20) {$B(x,10R)$};
 \node at (330.30,17.50) {$\gx$};
 \node at (261.60,58.40) {$y=x$};
 \node at (314.00,94.50) {(b)};
\end{tikzpicture}
\caption{An illustration of \eqref{eq:2.13}. The open path from $B_x$ to $S(x,10R)$ either meets
$\gx$, and its part after the last visit to $\gx$ (dashed line) starts in some $B_y$ visited by
$\gx$, see (a), or it does not meet $\gx$, and one can choose $y=x$, see (b).}\label{fig:1}
\end{figure}
To see this, we consider an open path in $\Gamma_x(10R)$. If it meets $\gamma$, we let $v$ be the
last point of $\gamma$ that it visits, and $y\in\cB(\gamma)$ be such that $v\in B_y$. The part of
the path after its visit to $v$ has no further point in common with $\gamma$, and hence crosses no
edge of $\cE(\gamma)$. If the path does not meet $\gamma$, we keep the whole path and set $y=x$,
which belongs to $\cB(\gamma)$ because $\gamma$ starts in $B_x$, see Fig.~\ref{fig:1}. In both
cases we have an open path that starts in $B_y$, crosses no edge of $\cE(\gamma)$, and ends in
$S(x,10R)$. Moreover, one has $|y-x|_\infty\le R+r<2R$, so that $S(x,10R)$ does not meet $B(y,R)$.
It follows that $F_y$ occurs, and this proves \eqref{eq:2.13}.

The event $F_y$ is increasing and we can choose the paths in \eqref{eq:2.12} to be stopped at
$S(y,R)$, so that $F_y$ only depends on finitely many edges in $\cE\setminus\cE(\gamma)$. By
Lemma~\ref{lem:path} and translation invariance, we thus find that
\begin{equation}\label{eq:2.14}
 \PP_p[\cN_x(10R)<\infty\mid\gx=\gamma]
 \stackrel{\eqref{eq:2.13}}{\le}\sum_{y\in\cB(\gamma)}\PP_p[F_y\mid\gx=\gamma]
 \stackrel{\eqref{eq:2.7}}{\le}\sum_{y\in\cB(\gamma)}\PP_p[F_y]\le k\,q .
\end{equation}
By \eqref{eq:2.11}, the left member of \eqref{eq:2.9} is at most $\frac1k$ times the left member of
\eqref{eq:2.14}, and hence at most $q$. This proves \eqref{eq:2.9}.

We now turn to the proof of \eqref{eq:2.10}. By \eqref{eq:2.2} and \eqref{eq:2.4}, the random
variable $1/\cN_x(10R)$ vanishes outside the event $\{B_x\lra S(x,R)\}$, which is the disjoint
union of the events $\{\gx=\gamma\}$, $\gamma\in\Gamma_x(R)$. Multiplying both members of
\eqref{eq:2.9} by $\PP_p[\gx=\gamma]$ and summing over $\gamma$, we see that the left member of
\eqref{eq:2.10} is at most $q\,\PP_p[B_x\lra S(x,R)]=q^2$. This completes the proof of
Proposition~\ref{prop:moment}.
\end{proof}

\begin{remark}\label{rem:choice}
The fact that $\gx$ minimizes the number of visited boxes has been used in \eqref{eq:2.11}. Indeed,
whether or not $\gx$ can be continued to distance $10R$, all open paths from $B_x$ to $S(x,10R)$
visit at least $\cN(\gx)$ boxes. The consideration of a minimum is also what makes the random
variable $1/\cN_x(10R)$ a non-decreasing function of the configuration, see \eqref{eq:2.3}, and
this will be crucial when we apply the BK inequality in the next section.\hfill$\square$
\end{remark}

\begin{remark}\label{rem:chemical}
Proposition~\ref{prop:moment} also has an interpretation in terms of the chemical distance. Indeed,
consider the case $r=0$, and let $D_R$ stand for the minimal number of edges of an open path from
$0$ to $S(0,R)$, with the convention that $D_R=\infty$ when there is no such path. Since
$\cN_0(R)=D_R+1$, it follows from \eqref{eq:2.10} that
\begin{equation}\label{eq:2.15}
 \EE_{p_c}\left[\frac1{D_{10R}+1}\right]\le\pi(R)^2.
\end{equation}
In particular, for all integers $m\ge 1$,
\begin{equation}\label{eq:2.16}
 \PP_{p_c}[D_{10R}\le m\mid 0\lra S(0,10R)]\le(m+1)\,\frac{\pi(R)^2}{\pi(10R)}.
\end{equation}
Thus, at scales at which $\pi(10R)$ and $\pi(R)$ are comparable, the chemical distance,
conditionally on the existence of an open connection, is unlikely to be much smaller than
$1/\pi(R)$.

In particular, suppose that the one-arm exponent $\eta_1$ exists, i.e., $\pi(R)=R^{-\eta_1+o(1)}$
as $R\to\infty$. Then, for every $\varepsilon>0$,
\begin{equation}\label{eq:2.17}
 \lim_{R\to\infty}\PP_{p_c}\big[D_{10R}\le R^{\eta_1-\varepsilon}\,\big|\,0\lra S(0,10R)\big]=0.
\end{equation}
Consequently, if the median of $D_R$ under $\PP_{p_c}[\,\cdot\mid 0\lra S(0,R)]$ behaves as
$R^{d_{\min}+o(1)}$, one has
\begin{equation}\label{eq:2.18}
 d_{\min}\ge\eta_1.
\end{equation}
The two exponents are expected to coincide in the mean-field regime, where both take the value $2$.
\end{remark}

\section{Disjoint crossings and the proof of Theorem
\texorpdfstring{\ref{thm:lower}}{0.1}}\label{sec:three}

In this section we bound the expected maximal number of open crossings from $B(0,R)$ to $S(0,100R)$
that do not visit a common box. The main result is Theorem~\ref{thm:crossings}. Combined with the
inverse moment bound of Proposition~\ref{prop:moment} and with Lemma~\ref{lem:annulus}, it quickly
leads to the proof of Theorem~\ref{thm:lower}.

We consider integers $0\le r<R$ and keep the notation of the previous sections. We say that two
paths are \emph{box-disjoint} when no box $B_x$, $x\in\LL$, is visited by both paths. We introduce
\begin{equation}\label{eq:3.1}
 \begin{aligned}
 M_{r,R}={}&\text{the maximal number of pairwise box-disjoint simple open paths}\\
           &\text{from $B(0,R)$ to $S(0,100R)$, stopped at $S(0,100R)$.}
 \end{aligned}
\end{equation}
When $r=0$, this is the maximal number of pairwise disjoint simple open paths from $B(0,R)$ to
$S(0,100R)$. In all cases, we have (see \eqref{eq:0.9} for notation)
\begin{equation}\label{eq:3.2}
 1_{H_R}\le M_{r,R}.
\end{equation}

\begin{theorem}\label{thm:crossings}
For all $p\in[0,1]$ and integers $0\le r<R$, one has (with $n=R/(r+1)$ as in \eqref{eq:1.4})
\begin{equation}\label{eq:3.3}
 \EE_p[M_{r,R}]\le c\,n^d\,\pi_p(r,10R)\,\EE_p\Big[\frac1{\cN_0(10R)}\Big]\le c\,n^d\,\pi_p(r,R)^3.
\end{equation}
\end{theorem}

\begin{proof}
For $x\in\LL$ we introduce the non-negative random variable
\begin{equation}\label{eq:3.4}
 W_x=\int_0^1 1_{\{1/\cN_x(10R)\ge t\}\circ\{B_x\lra S(x,10R)\}}\,dt,
\end{equation}
where for each $0<t\le 1$ the event under the integral refers to the disjoint occurrence of two
increasing events, see \eqref{eq:2.3}.

We first bound the expectation of $W_x$. For each $0<t\le 1$ we can apply the BK inequality.
Integrating over $t$, and using that $1/\cN_x(10R)\le 1$ as well as \eqref{eq:2.5}, we obtain
\begin{equation}\label{eq:3.5}
 \EE_p[W_x]\le\pi_p(r,10R)\int_0^1\PP_p[1/\cN_x(10R)\ge t]\,dt
 =\pi_p(r,10R)\,\EE_p\Big[\frac1{\cN_0(10R)}\Big].
\end{equation}
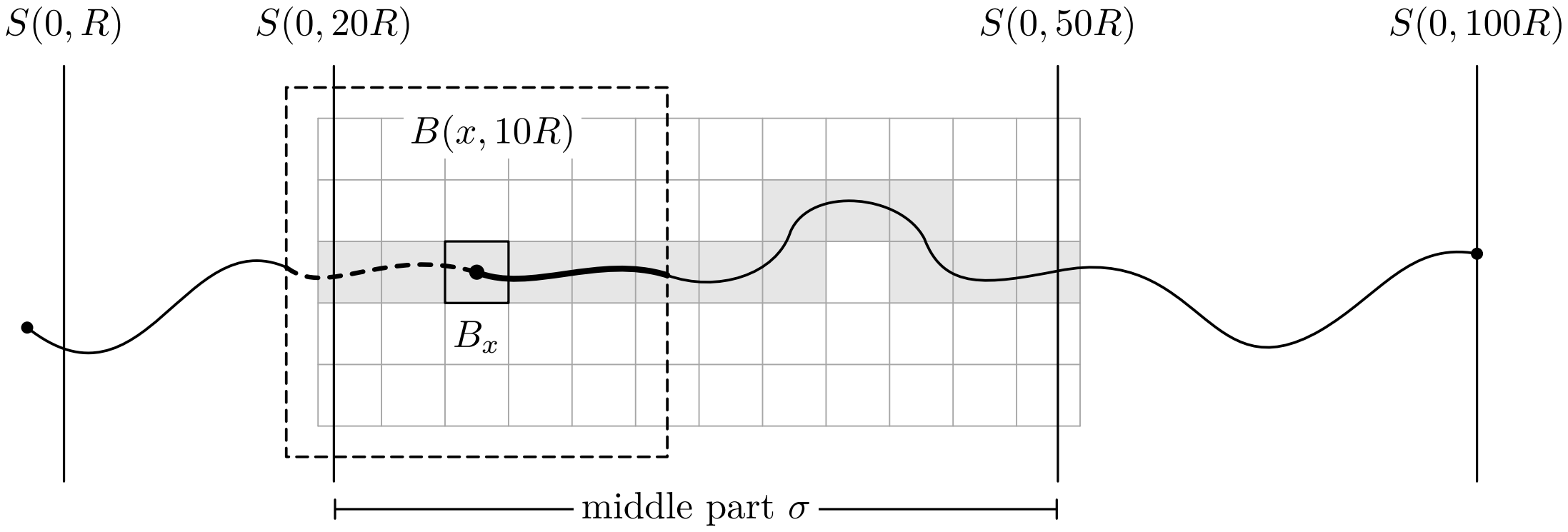
\begin{figure}[tbp]
\centering
\begin{tikzpicture}[x=1bp,y=-1bp,font=\small,line join=round,line cap=round,inner sep=0pt]
 \path[fill=black!10] (85.15,65.26) rectangle (101.81,81.42);
 \path[fill=black!10] (101.81,65.26) rectangle (118.48,81.42);
 \path[fill=black!10] (118.48,65.26) rectangle (135.15,81.42);
 \path[fill=black!10] (135.15,65.26) rectangle (151.82,81.42);
 \path[fill=black!10] (151.82,65.26) rectangle (168.49,81.42);
 \path[fill=black!10] (168.49,65.26) rectangle (185.15,81.42);
 \path[fill=black!10] (185.15,65.26) rectangle (201.82,81.42);
 \path[fill=black!10] (201.82,65.26) rectangle (218.49,81.42);
 \path[fill=black!10] (235.16,65.26) rectangle (251.82,81.42);
 \path[fill=black!10] (251.82,65.26) rectangle (268.49,81.42);
 \path[fill=black!10] (268.49,65.26) rectangle (285.16,81.42);
 \path[fill=black!10] (201.82,49.10) rectangle (218.49,65.26);
 \path[fill=black!10] (218.49,49.10) rectangle (235.16,65.26);
 \path[fill=black!10] (235.16,49.10) rectangle (251.82,65.26);
 \path[draw=black!35,line width=0.35bp] (85.15,113.73) -- (85.15,32.94);
 \path[draw=black!35,line width=0.35bp] (101.81,113.73) -- (101.81,32.94);
 \path[draw=black!35,line width=0.35bp] (118.48,113.73) -- (118.48,32.94);
 \path[draw=black!35,line width=0.35bp] (135.15,113.73) -- (135.15,32.94);
 \path[draw=black!35,line width=0.35bp] (151.82,113.73) -- (151.82,32.94);
 \path[draw=black!35,line width=0.35bp] (168.49,113.73) -- (168.49,32.94);
 \path[draw=black!35,line width=0.35bp] (185.15,113.73) -- (185.15,32.94);
 \path[draw=black!35,line width=0.35bp] (201.82,113.73) -- (201.82,32.94);
 \path[draw=black!35,line width=0.35bp] (218.49,113.73) -- (218.49,32.94);
 \path[draw=black!35,line width=0.35bp] (235.16,113.73) -- (235.16,32.94);
 \path[draw=black!35,line width=0.35bp] (251.82,113.73) -- (251.82,32.94);
 \path[draw=black!35,line width=0.35bp] (268.49,113.73) -- (268.49,32.94);
 \path[draw=black!35,line width=0.35bp] (285.16,113.73) -- (285.16,32.94);
 \path[draw=black!35,line width=0.35bp] (85.15,113.73) -- (285.16,113.73);
 \path[draw=black!35,line width=0.35bp] (85.15,97.57) -- (285.16,97.57);
 \path[draw=black!35,line width=0.35bp] (85.15,81.42) -- (285.16,81.42);
 \path[draw=black!35,line width=0.35bp] (85.15,65.26) -- (285.16,65.26);
 \path[draw=black!35,line width=0.35bp] (85.15,49.10) -- (285.16,49.10);
 \path[draw=black!35,line width=0.35bp] (85.15,32.94) -- (285.16,32.94);
 \path[draw,line width=0.60bp] (18.47,128.27) -- (18.47,19.21);
 \path[draw,line width=0.60bp] (89.31,128.27) -- (89.31,19.21);
 \path[draw,line width=0.60bp] (279.33,128.27) -- (279.33,19.21);
 \path[draw,line width=0.60bp] (389.33,128.27) -- (389.33,19.21);
 \path[draw,line width=0.60bp] (118.48,65.26) rectangle (135.15,81.42);
 \path[draw,line width=0.70bp,dash pattern=on 2.98883bp off 1.99255bp] (76.81,24.86) rectangle (176.82,121.81);
 \path[fill=black!0] (107.72,30.51) rectangle (154.24,43.46);
 \path[draw,line width=0.70bp] (8.81,87.88)
    .. controls (39.81,112.44) and (49.98,60.41) .. (76.81,72.04);
 \path[draw,line width=1.20bp,dash pattern=on 2.98883bp off 2.98883bp] (76.81,72.04)
    .. controls (87.65,80.45) and (102.65,66.39) .. (126.82,73.34);
 \path[draw,line width=1.59bp] (126.82,73.34)
    .. controls (140.65,78.99) and (158.82,68.49) .. (176.82,74.15);
 \path[draw,line width=0.70bp] (176.82,74.15)
    .. controls (189.82,78.83) and (205.49,74.15) .. (209.16,62.67)
    .. controls (214.49,50.55) and (238.32,52.82) .. (244.32,64.61)
    .. controls (249.49,78.18) and (260.83,76.57) .. (279.33,73.01)
    .. controls (317.33,65.42) and (317.83,106.14) .. (348.16,88.69)
    .. controls (363.83,79.48) and (371.67,65.26) .. (389.33,68.49);
 \path[fill=black!100] (8.81,87.88) circle (1.59bp);
 \path[fill=black!100] (389.33,68.49) circle (1.59bp);
 \path[fill=black!100] (126.82,73.34) circle (1.99bp);
 \path[fill=black!0] (119.04,84.66) rectangle (134.60,95.95);
 \path[draw,line width=0.60bp] (89.76,135.55) -- (278.88,135.55);
 \path[draw,line width=0.60bp] (89.61,138.04) -- (89.61,133.05);
 \path[draw,line width=0.60bp] (279.03,133.05) -- (279.03,138.04);
 \path[fill=black!0] (152.17,129.15) rectangle (216.47,141.94);
 \node at (18.50,8.60) {$S(0,R)$};
 \node at (89.30,8.60) {$S(0,20R)$};
 \node at (279.30,8.60) {$S(0,50R)$};
 \node at (389.30,8.60) {$S(0,100R)$};
 \node at (131.00,37.00) {$B(x,10R)$};
 \node at (126.80,90.30) {$B_x$};
 \node at (184.40,135.50) {middle part $\sigma$};
\end{tikzpicture}
\caption{A schematic representation of a crossing, with the spheres $S(0,\cdot)$ drawn as vertical
lines. Each of the $k=\cN(\sigma)$ shaded boxes visited by the middle part $\sigma$ receives the
mass $1/k$. The arm represented by the thick line remains in $\sigma$ until it reaches $S(x,10R)$.
The other arm (dashed line) may leave $\sigma$.}\label{fig:2}
\end{figure}

We now derive a lower bound on the sum of the $W_x$. We consider a simple open path from $B(0,R)$
to $S(0,100R)$, stopped at $S(0,100R)$, and denote by $\sigma$ its middle part, that is, the
portion of the path between its last visit to $S(0,20R)$ prior to its first visit to $S(0,50R)$,
and this first visit to $S(0,50R)$, see Fig.~\ref{fig:2}. We claim that
\begin{equation}\label{eq:3.6}
 W_x\ge\frac1{\cN(\sigma)},\quad\text{for all $x\in\cB(\sigma)$}.
\end{equation}
To prove this claim, we consider $x\in\cB(\sigma)$ and a point $v$ of $\sigma$ in $B_x$. Since
$20R\le |v|_\infty\le 50R$, one has
\begin{equation}\label{eq:3.7}
 19R\le|x|_\infty\le 51R,
\end{equation}
and therefore both end points of the crossing, which lie in $B(0,R)$ and $S(0,100R)$, are outside
$B(x,10R)$. We can thus follow the crossing from $v$ in both directions until it reaches $S(x,10R)$
for the first time. As the crossing is simple, this produces two arms from $B_x$ to $S(x,10R)$ that
cross disjoint sets of open edges. Moreover, the end points of $\sigma$ are at mutual
$|\cdot|_\infty$-distance at least $30R$, whereas $B(x,10R)$ has diameter $20R$. Hence, at least
one of the end points of $\sigma$ lies outside $B(x,10R)$, and the arm in the corresponding
direction reaches $S(x,10R)$ without leaving $\sigma$. This arm belongs to $\Gamma_x(10R)$ and
visits at most $\cN(\sigma)$ boxes. The set of edges that it crosses ensures the occurrence of
$\{1/\cN_x(10R)\ge t\}$ for all $0<t\le 1/\cN(\sigma)$, and the set of edges crossed by the other
arm ensures the occurrence of $\{B_x\lra S(x,10R)\}$. The claim \eqref{eq:3.6} follows.

Summing \eqref{eq:3.6} over $x\in\cB(\sigma)$, we see that the crossing contributes at least one
unit to the sum of the $W_x$, $x\in\cB(\sigma)$. Choose a collection of $M_{r,R}$ pairwise
box-disjoint crossings as in \eqref{eq:3.1}, the corresponding sets $\cB(\sigma)$ are pairwise
disjoint, and contained in $\LL\cap B(0,51R)$ by \eqref{eq:3.7}. We have thus shown that
\begin{equation}\label{eq:3.8}
 M_{r,R}\le\sum_{x\in\LL\cap B(0,51R)}W_x.
\end{equation}
The sum in \eqref{eq:3.8} contains at most $(1+102R/(2r+1))^d\le (103\,n)^d$ terms. Taking
expectations and using \eqref{eq:3.5}, we find the first inequality of \eqref{eq:3.3}. The second
inequality now follows from Proposition \ref{prop:moment} and the fact that
$\pi_p(r,10R)\le\pi_p(r,R)$. This completes the proof of Theorem \ref{thm:crossings}.
\end{proof}

By \eqref{eq:3.2} and \eqref{eq:3.3}, we have in particular obtained the bound announced in
\eqref{eq:0.12}.

\begin{corollary}\label{cor:cubic}
For all $p\in[0,1]$ and integers $0\le r<R$, one has
\begin{equation}\label{eq:3.9}
 \PP_p[H_R]\le c\,n^d\,\pi_p(r,R)^3.
\end{equation}
\end{corollary}

We can now complete the proof of Theorem~\ref{thm:lower}.

\begin{proof}[Proof of Theorem~\ref{thm:lower}]
We choose $p=p_c$ in \eqref{eq:3.9}. By Lemma~\ref{lem:annulus} with $b=100$ and $s=R$, the left
member of \eqref{eq:3.9} is at least $c(100)>0$. We thus find that $\pi_{p_c}(r,R)^3\ge
c'\,n^{-d}$, for all $0\le r<R$, and \eqref{eq:0.6} follows by taking cube roots. The claim
\eqref{eq:0.7} is the special case $r=0$ of \eqref{eq:0.6}. This completes the proof of
Theorem~\ref{thm:lower}.
\end{proof}

\begin{remark}\label{rem:surface}
It is instructive to see what happens when one gives a unit mass to each of the boxes visited by
$\sigma$, in place of the mass $1/\cN(\sigma)$. The above argument then shows that the expected
number of $x\in\LL\cap B(0,51R)$ for which $\{B_x\lra S(x,10R)\}\circ\{B_x\lra S(x,10R)\}$ occurs
is at most $c\,n^d\,\pi_p(r,R)^2$. On the other hand, on the event $H_R$ this number is at least
$\cN(\sigma)$, and $\cN(\sigma)\ge 30R/(2r+1)\ge 15n$, since the end points of $\sigma$ are at
distance at least $30R$. In this fashion one simply recovers the bound \eqref{eq:1.6} of
Proposition~\ref{prop:surface}. The improvement in \eqref{eq:3.9} thus stems from the additional
factor $\pi_p(r,R)$ in the bound on the inverse moment in \eqref{eq:2.10}.\hfill$\square$
\end{remark}

\section{Proof of Theorem \texorpdfstring{\ref{thm:divergence}}{0.2}}\label{sec:four}

In this section we prove Theorem~\ref{thm:divergence}. We first derive in Lemma~\ref{lem:remote} a
variant of the bound \eqref{eq:0.12}, where the outer sphere can be arbitrarily far from the inner
ball. We then consider two independent configurations at criticality, and introduce the notion of
contact, see \eqref{eq:contact}. In Lemma~\ref{lem:coupling} we glue the two configurations together,
and bound the probability of crossing an annulus in terms of the probability that there is a contact
in $B(0,N)$. In Lemma~\ref{lem:refine} we show that the expected number of boxes of side $s$
containing a contact increases in a quantitative fashion when $s$ is replaced by a much smaller scale.
Combining these two lemmas, we obtain a quantitative version of Theorem~\ref{thm:divergence}, see
\eqref{eq:scales}.

Throughout this section, we use the notation of Sections~1 to~3 with $r=0$. In particular, by
\eqref{eq:1.3}, one has $\cB(\gamma)=\gamma$ and $\cN(\gamma)=|\gamma|$ for any path $\gamma$, and the
random variable $\cN_x(t)$ in \eqref{eq:2.1} is the minimal number of points visited by an open path
from $x$ to $S(x,t)$.

We begin with the variant of \eqref{eq:0.12} mentioned above. In essence, one of the three factors
$\pi(t)$ is now replaced by $\pi(v)$, where $v$ will typically be much larger than $t$. This flexibility in the choice of scales will be useful in the proof of Lemma~\ref{lem:refine}.

\begin{lemma}\label{lem:remote}
For all integers $t,v\ge 1$, one has
\begin{equation}\label{eq:remote}
 \mathbb P_{p_c}[B(0,8t)\longleftrightarrow S(0,200t+v)]
 \le c\,t^d\,\pi(t)^2\,\pi(v).
\end{equation}
\end{lemma}

The proof follows the same lines as those of Proposition~\ref{prop:moment} and Theorem~\ref{thm:crossings}, allowing for different scales in the inverse moment estimate and in the weighted counting argument. We omit the details.

We now turn to the notion of contact. We consider two independent configurations
$\omega^1,\omega^2$ with law $\mathbb P_{p_c}$, and write $\mathbf P=\mathbb P_{p_c}\otimes\mathbb
P_{p_c}$ for their joint law and $\mathbf E$ for the corresponding expectation. Given an integer $N\ge
1$, we say that there is a \emph{contact} at $x\in\mathbb Z^d$ when
\begin{equation}\label{eq:contact}
\begin{aligned}
 \omega^1\in\{x\longleftrightarrow S(x,2N)\}\circ
                 \{x\longleftrightarrow S(x,2N)\}\quad\hbox{and}\quad
 \omega^2\in\{x\longleftrightarrow S(x,2N)\}.
\end{aligned}
\end{equation}
In other words, $x$ is the origin of two disjoint arms in $\omega^1$ and of one arm in $\omega^2$,
which all reach distance $2N$. We denote by $\mathcal C_N$ the set of contacts in $B(0,N)$. By
independence, translation invariance, and the BK inequality, one has
\begin{equation}\label{eq:count}
 \mathbf E[|\mathcal C_N|]\le (2N+1)^d\,\pi(2N)^3\le 3^d\,N^d\,\pi(N)^3.
\end{equation}

The next lemma contains the first main step of the proof of Theorem~\ref{thm:divergence}. It bounds
the probability of crossing an annulus in terms of the probability that there is a contact in
$B(0,N)$. We will later choose $J$ appropriately, and use this lemma to infer that the latter
probability is bounded away from zero.

\begin{lemma}\label{lem:coupling}
For all integers $N,J\ge 1$, with $R=2JN$, one has
\begin{equation}\label{eq:coupling}
 \mathbb P_{p_c}[B(0,R)\longleftrightarrow S(0,201R)]
 \le c_1 J^d\big(2^{-J} N^d\pi(N)^3+J\,\mathbf P[\mathcal C_N\ne\varnothing]\big).
\end{equation}
\end{lemma}

\begin{proof}
We consider a sequence of annuli that become narrower as $i$ decreases. Namely, for $0\le i\le J$
we set
\begin{equation}\label{eq:annuli}
 a_i=2R-2iN\quad\hbox{and}\quad b_i=200R+2iN.
\end{equation}
We denote by $X_i$ the maximal number of pairwise disjoint simple open paths from $B(0,a_i)$ to
$S(0,b_i)$, stopped at $S(0,b_i)$, so that
\[
 \{X_i\ge1\}=\{B(0,a_i)\longleftrightarrow S(0,b_i)\}.
\]
When $i=J$, one has $a_J=R$ and $b_J=201R$, and hence $\PP_{p_c}[X_J\ge 1]$ coincides with the left
member of \eqref{eq:coupling}. On the other hand, when $i=0$, one has $a_0=2R$ and $b_0=200R$, so that
$X_0=M_{0,2R}$ in the notation of \eqref{eq:3.1}. By Theorem~\ref{thm:crossings} and the fact that
$\pi(\cdot)$ is non-increasing, we thus find that
\begin{equation}\label{eq:ends}
 \mathbb E_{p_c}[X_0]\le c\,(2R)^d\,\pi(2R)^3\le c'\,J^d\,N^d\,\pi(N)^3.
\end{equation}

The heart of the matter is the comparison of $X_i$ with $X_{i+1}$. For this purpose, we glue the
two configurations together. We consider $0\le i<J$, and explore in $\omega^2$ all the clusters
in $B(0,b_{i+1})$ that meet the sphere $S(0,b_{i+1})$. We denote their union by
\[
 K=\{y\in B(0,b_{i+1}):y\longleftrightarrow S(0,b_{i+1})\text{ in }\omega^2\}.
\]
We then introduce a third configuration $\omega^3$, for which the edges of $B(0,b_{i+1})$ that do
not touch $K$ are sampled anew with the help of $\omega^1$. That is, for $e\in\cE$, we set
\begin{equation}\label{eq:resample}
 \omega^3(e)=
 \begin{cases}
 \omega^1(e),&\text{if both end points of $e$ belong to $B(0,b_{i+1})\setminus K$},\\
 \omega^2(e),&\text{otherwise}.
 \end{cases}
\end{equation}
We claim that $\omega^3$ has law $\PP_{p_c}$ as well. To see this, we perform the exploration step
by step. We start from the points of $S(0,b_{i+1})$, and at each step we examine, in some fixed order,
an edge between points of $B(0,b_{i+1})$ that has not been examined yet, and is incident to a point
already reached. When this edge is open, we add its other end point to the set of points already
reached. When the exploration stops, this set coincides with $K$, and the edges that have been examined
are precisely the edges between points of $B(0,b_{i+1})$ that are incident to $K$. Conditionally on
their states, the other edges retain their product law. Since $\omega^1$ and $\omega^2$ are
independent, our claim follows.

\begin{figure}[htb]
\captionsetup{font={small,color=black},labelfont={color=black}}
\centering
\begin{tikzpicture}[x=1bp,y=1bp,font=\small,line cap=round,line join=round]
 \foreach \X/\A in {0/{a_{i+1}},65/{a_i},303/{b_i},368/{b_{i+1}}}{
   \draw[line width=.55pt] (\X,0) -- (\X,85) node[above=2pt] {$S(0,\A)$};
 }
 \draw[line width=.75pt] (0,27) .. controls (21,12) and (46,59) .. (65,47);
 \draw[line width=1.4pt] (65,47) .. controls (93,27) and (107,68) .. (132,57)
     .. controls (151,48) and (162,39) .. (181,45)
     .. controls (208,54) and (216,10) .. (246,24)
     .. controls (270,35) and (282,20) .. (303,32);
 \draw[line width=.75pt] (303,32) .. controls (326,44) and (340,13) .. (368,26);
 \draw[dashed,line width=.9pt] (181,45) .. controls (199,83) and (214,52) .. (233,62)
     .. controls (263,78) and (269,46) .. (303,60)
     .. controls (320,67) and (346,80) .. (368,68);
 \fill (181,45) circle (2.1);
 \node[below=2pt] at (181,45) {$x$};
 \node at (122,38) {$\omega^1$};
 \node at (256,77) {$\omega^2$};
 \foreach \a/\b in {0/65,303/368}{
   \draw[|-|,line width=.5pt] (\a,-6) -- node[fill=white,inner sep=2pt] {$2N$} (\b,-6);
 }
\end{tikzpicture}
\caption{A schematic representation of a contact, with the spheres $S(0,\cdot)$ drawn as vertical
lines. The middle part (thick line) of a crossing present in $\omega^1$ meets at $x$ a cluster of
$\omega^2$ attached to $S(0,b_{i+1})$. The dashed line represents the connection of $x$ to
$S(0,b_{i+1})$ in $\omega^2$. It provides the third arm in \eqref{eq:contact}.}\label{fig:contact}
\end{figure}
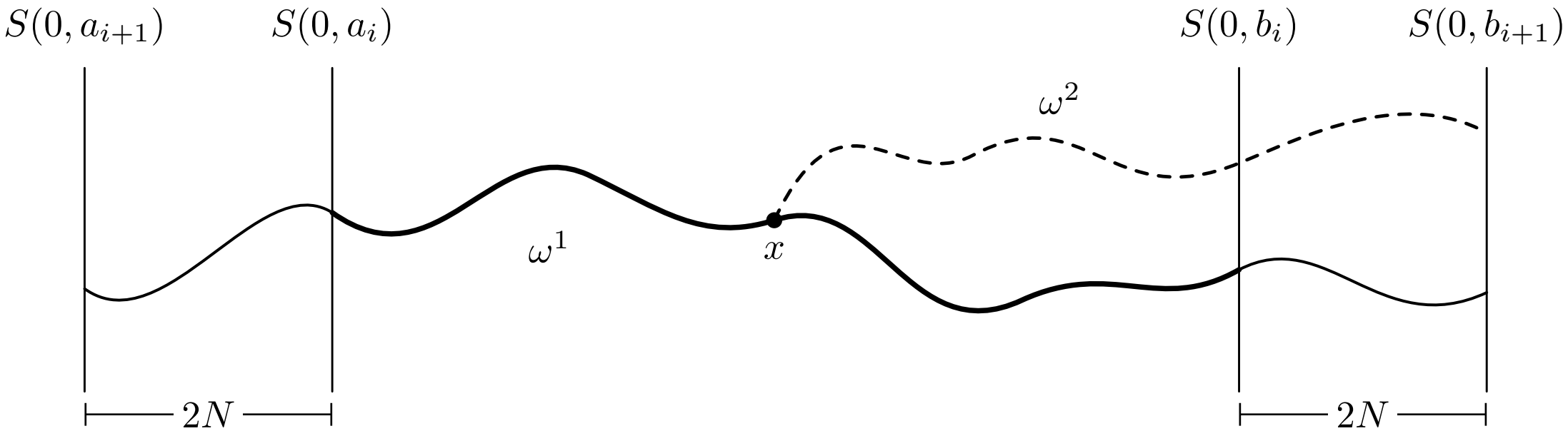

Next, for $j=1,2$, we choose in $\omega^j$ a collection of $X_{i+1}(\omega^j)$ pairwise disjoint
simple open paths from $B(0,a_{i+1})$ to $S(0,b_{i+1})$, stopped at $S(0,b_{i+1})$. For each of
these paths, we refer to the portion between its last visit to $S(0,a_i)$ prior to its first visit to
$S(0,b_i)$, and this first visit to $S(0,b_i)$, as its middle part. The middle part is itself a simple
path from $B(0,a_i)$ to $S(0,b_i)$, stopped at $S(0,b_i)$. We now investigate which middle parts are
open in $\omega^3$.

The paths chosen in $\omega^2$ are contained in $K$, and in view of \eqref{eq:resample} they remain
open in $\omega^3$. As for a path chosen in $\omega^1$, its middle part remains open in $\omega^3$ as
soon as it does not meet $K$. On the other hand, when it meets $K$ at some point $x$, we claim that
there is a contact at $x$, see Fig.~\ref{fig:contact}. Indeed, one has $a_i\le|x|_\infty\le b_i$ and
$a_i-a_{i+1}=b_{i+1}-b_i=2N$, so that both end points of the path are at distance at least $2N$ from
$x$. Following the path from $x$ in both directions, we obtain the two disjoint arms in $\omega^1$.
Moreover, since $x$ belongs to $K$, it is linked to $S(0,b_{i+1})$ in $\omega^2$, and this yields the
arm in $\omega^2$. This proves our claim.

Thus, when there is no contact in $B(0,201R)$, the middle parts of the paths chosen in $\omega^1$ do
not meet $K$, and in particular do not meet the paths chosen in $\omega^2$. The two collections of
middle parts then consist of pairwise disjoint paths that are open in $\omega^3$, and $X_i(\omega^3)$
is at least $X_{i+1}(\omega^1)+X_{i+1}(\omega^2)$. Since $B(0,201R)$ can be covered by at most
$c\,J^d$ translates of $B(0,N)$, a union bound and translation invariance now yield that
\begin{equation}\label{eq:add}
 \mathbf P\big[X_i(\omega^3)<X_{i+1}(\omega^1)+X_{i+1}(\omega^2)\big]
 \le c\,J^d\,\mathbf P[\mathcal C_N\ne\varnothing].
\end{equation}

We will now iterate this comparison. In order to avoid having to bound the number of disjoint
crossings on the exceptional event in \eqref{eq:add}, we truncate this number in a suitable fashion.
More precisely, we claim that
\begin{equation}\label{eq:trunc}
 \mathbb E_{p_c}\big[1\wedge(2^{i-J}X_i)\big]\ge
 \mathbb E_{p_c}\big[1\wedge(2^{i+1-J}X_{i+1})\big]
 -c\,J^d\,\mathbf P[\mathcal C_N\ne\varnothing].
\end{equation}
To see this, we note that outside the event in \eqref{eq:add} the quantity $2^{i-J}X_i(\omega^3)$ is
at least equal to the arithmetic mean of $2^{i+1-J}X_{i+1}(\omega^1)$ and
$2^{i+1-J}X_{i+1}(\omega^2)$. Since the function $u\mapsto 1\wedge u$ is non-decreasing and concave on
$[0,\infty)$, the same holds after truncation of these three quantities at the value one. On the event
in \eqref{eq:add} the truncated quantities are at most one. Taking expectations, and using
\eqref{eq:add} as well as the fact that $\omega^1$, $\omega^2$ and $\omega^3$ have the same law, we
obtain \eqref{eq:trunc}.

Since $1\wedge X_J=1_{\{X_J\ge 1\}}$, we can add the inequalities \eqref{eq:trunc} over $0\le i<J$,
and find that
\[
 \mathbb P_{p_c}[B(0,R)\longleftrightarrow S(0,201R)]
 \le 2^{-J}\mathbb E_{p_c}[X_0]+c\,J^{d+1}\mathbf P[\mathcal C_N\ne\varnothing].
\]
Together with \eqref{eq:ends}, this proves \eqref{eq:coupling}, and completes the proof of
Lemma~\ref{lem:coupling}.
\end{proof}

We now turn to the second main step of the proof of Theorem~\ref{thm:divergence}, and look at the
set $\mathcal C_N$ on successively smaller scales. For $s=2^k$, with $k\ge 0$ integer, we denote by
$\mathcal D_s$ the partition of $\mathbb Z^d$ into the boxes $D=z+\{0,\ldots,s-1\}^d$, $z\in s\mathbb
Z^d$, and we refer to $z$ as the corner of $D$. For fixed $N$, we introduce the expected number of boxes in
$\mathcal D_s$ that contain a point of $\mathcal C_N$, omitting the dependence on $N$ in the notation:
\begin{equation}\label{eq:boxes}
 Z_s=\sum_{D\in\mathcal D_s}\mathbf P[D\cap\mathcal C_N\ne\varnothing].
\end{equation}
Let us stress that the set $\mathcal C_N$ does not depend on $s$: the distance $2N$ in
\eqref{eq:contact} remains fixed when we pass from $s$ to a smaller power $s'$ of $2$. Since
$\mathcal D_{s'}$ is then a refinement of $\mathcal D_s$, it follows from \eqref{eq:count} that
\begin{equation}\label{eq:bounds}
 \mathbf P[\mathcal C_N\ne\varnothing]\le Z_s\le Z_{s'}
 \le\mathbf E[|\mathcal C_N|]\le 3^d\,N^d\,\pi(N)^3 .
\end{equation}
The next lemma provides a quantitative version of the second inequality in \eqref{eq:bounds}. When
$Z_s$ is bounded away from zero, it shows that $Z_{s'}-Z_s$ is bounded away from zero as well, as soon
as $s'/s$ is small enough.

\begin{lemma}\label{lem:refine}
Consider $A\ge 1$, an integer $N\ge 1$ and powers $s'<s$ of $2$ with $s\le N/256$. If
$N^{d/3}\pi(N)\le A$ and $s^{d/3}\pi(s)\le A$, then
\begin{equation}\label{eq:gain}
 Z_{s'}-Z_s\ge\frac{Z_s}{2}\left(\frac{Z_s}{c_2 A^9}
                      - A^3\Big(\frac{s'}s\Big)^d\right).
\end{equation}
\end{lemma}

\begin{proof}
For $D\in\mathcal D_s$ with corner $z$, we denote by $\mathcal G_D$ the $\sigma$-algebra generated
in both configurations by the states of the edges with at least one end point outside $B(z,8s)$. We
refer to the other edges, i.e.\ to the edges between points of $B(z,8s)$, as the remaining edges, and
set
\[
 p_D=\mathbf P[D\cap\mathcal C_N\ne\varnothing\mid\mathcal G_D].
\]
The proof has two ingredients. On the one hand, the expected number of boxes $D$ for which $p_D$
does not vanish is bounded, see \eqref{eq:possible}. On the other hand, conditionally on
$\mathcal G_D$, the presence of a contact in one part of $D$ favors the presence of a contact in the
rest of $D$, see \eqref{eq:association}.

We begin with the first ingredient, and claim that
\begin{equation}\label{eq:possible}
 \sum_{D\in\mathcal D_s}\mathbf P[p_D>0]\le c_2 A^9 .
\end{equation}
To see this, we consider $D\in\mathcal D_s$ with corner $z$. When $p_D>0$, the states of the
remaining edges can be chosen in such a way that there is a contact at some $x\in D\cap B(0,N)$. The
end points on $S(x,2N)$ of the three arms in \eqref{eq:contact} are then at distance at least $2N-s\ge
200s+N$ from $z$, since $N\ge 256s$. After its last visit to $B(z,8s)$, each of these arms only
crosses edges that have an end point outside $B(z,8s)$, and the states of these edges have not been
modified. As a result, on the event $\{p_D>0\}$, there are two disjoint connections in $\omega^1$, and
one connection in $\omega^2$, between $B(z,8s)$ and $S(z,200s+N)$. By independence, the BK inequality,
translation invariance, and Lemma~\ref{lem:remote} with $t=s$ and $v=N$, we thus find that
\[
 \begin{aligned}
 \mathbf P[p_D>0]
 \le\mathbb P_{p_c}[B(z,8s)\longleftrightarrow S(z,200s+N)]^3\le c\,s^{3d}\,\pi(s)^6\,\pi(N)^3
 \le c\,A^9\Big(\frac{s}{N}\Big)^d ,
 \end{aligned}
\]
where we have used in the last step that $s^{d/3}\pi(s)$ and $N^{d/3}\pi(N)$ are at most $A$. Since
$p_D$ vanishes when $D$ does not meet $B(0,N)$, and at most $c\,(N/s)^d$ boxes of $\mathcal D_s$ meet
$B(0,N)$, the claim \eqref{eq:possible} follows.

We now turn to the second ingredient. We consider a box $D'\in\mathcal D_{s'}$ contained in $D$,
and first bound the conditional probability that $D'$ contains a contact. When there is a contact at
$x\in D'$, we only retain the parts of the three arms up to their first visit to $S(x,s)$. Since
$B(x,s)\subseteq B(z,2s)$, they solely involve remaining edges, and the states of these edges in both
configurations are independent of $\mathcal G_D$. By a union bound over $x\in D'$, we thus obtain, as
in \eqref{eq:count},
\begin{equation}\label{eq:small}
 \mathbf P[D'\cap\mathcal C_N\ne\varnothing\mid\mathcal G_D]
 \le (s')^d\,\pi(s)^3\le A^3\Big(\frac{s'}s\Big)^d .
\end{equation}

Next, we observe that, conditionally on $\mathcal G_D$, the presence of a contact in $D'$ and the
presence of a contact in $D\setminus D'$ are both increasing events in the states of the remaining
edges. By \eqref{eq:small}, the conditional probability of the latter event is at least
$p_D-A^3(s'/s)^d$. The Harris--FKG inequality thus implies that
\begin{equation}\label{eq:association}
 \begin{aligned}
 \mathbf P[D'\cap\mathcal C_N\ne\varnothing,\ (D\setminus D')\cap\mathcal C_N\ne\varnothing\mid\mathcal G_D]\ge\mathbf P[D'\cap\mathcal C_N\ne\varnothing\mid\mathcal G_D]\,
 \left(p_D-A^3\Big(\frac{s'}s\Big)^d\right)_+ .
 \end{aligned}
\end{equation}

We will now sum this inequality over the boxes $D'\in\mathcal D_{s'}$ contained in $D$. We let
$Y$ stand for the number of these boxes that meet $\mathcal C_N$. When $Y\ge 2$, each of the $Y$ boxes
is counted in the sum of the left members of \eqref{eq:association}, because there is at least one
other such box, and no box is counted when $Y\le 1$. The sum of the left members is therefore equal to
$\mathbf E[Y\,1_{\{Y\ge 2\}}\mid\mathcal G_D]$, whereas the sum of the right members equals $\mathbf
E[Y\mid\mathcal G_D]\,(p_D-A^3(s'/s)^d)_+$. As $Y\,1_{\{Y\ge 2\}}\le 2(Y-1_{\{Y\ge 1\}})$ and
$\mathbf E[Y\mid\mathcal G_D]\ge\mathbf P[Y\ge 1\mid\mathcal G_D]=p_D$, we find that
\[
 2\big(\mathbf E[Y\mid\mathcal G_D]-p_D\big)\ge p_D^2-A^3\Big(\frac{s'}s\Big)^d p_D .
\]
Taking expectations and summing over $D\in\mathcal D_s$, we obtain in view of \eqref{eq:boxes} that
\begin{equation}\label{eq:sumgain}
 2(Z_{s'}-Z_s)\ge\sum_{D\in\mathcal D_s}\mathbf E[p_D^2]-A^3\Big(\frac{s'}s\Big)^d Z_s.
\end{equation}
There remains to bound from below the sum in the right member of \eqref{eq:sumgain}. By the
Cauchy--Schwarz inequality and \eqref{eq:possible}, one has
\[
 Z_s^2=\Big(\sum_D\mathbf E[p_D\,1_{\{p_D>0\}}]\Big)^2
 \le c_2 A^9\sum_D\mathbf E[p_D^2].
\]
Inserting this bound in \eqref{eq:sumgain}, we find \eqref{eq:gain}. This completes the proof of
Lemma~\ref{lem:refine}.
\end{proof}

We are now ready to complete the proof of Theorem~\ref{thm:divergence}. We will in fact prove a
quantitative statement, which bounds the number of dyadic scales $R$ for which $R^{d/3}\pi(R)$ does
not exceed a given level $A$.

\begin{proof}[Proof of Theorem~\ref{thm:divergence}]
The main task is to show that for all $A\ge 1$ one has
\begin{equation}\label{eq:scales}
 \big|\{k\ge 0:2^{kd/3}\,\pi(2^k)\le A\}\big|
 \le c\,A^9\big(\log(2A)\big)^{d+2},
\end{equation}
where $k$ runs over the non-negative integers.

To this end, we consider an arbitrary non-empty finite subset of the set in \eqref{eq:scales},
and denote by $N$ the largest of the corresponding powers of $2$. In particular, one has
$N^{d/3}\pi(N)\le A$. We set $J=\lceil c_3\log(2A)\rceil$ and $R=2JN$, where the constant $c_3$
will be chosen below. By Lemmas~\ref{lem:annulus} and~\ref{lem:coupling}, we find that
\[
 0<c(201)\le\mathbb P_{p_c}[B(0,R)\longleftrightarrow S(0,201R)]
 \le c_1 J^d\big(2^{-J}A^3+J\,\mathbf P[\mathcal C_N\ne\varnothing]\big).
\]
Since $2A\le e^{J/c_3}$, we can choose $c_3$ large enough so that $c_1 J^d 2^{-J}A^3\le c(201)/2$,
and so that, in addition, the last inequality in \eqref{eq:floor} below holds. In view of
\eqref{eq:bounds}, it then follows that for each power $s$ of $2$,
\begin{equation}\label{eq:floor}
 Z_s\ge\mathbf P[\mathcal C_N\ne\varnothing]\ge
 \frac{c(201)}{2c_1 J^{d+1}}\ge 2c_2 A^{12}\,2^{-dJ}.
\end{equation}

We now consider a power $s$ of $2$ such that $2^J\le s\le N/256$ and $s^{d/3}\pi(s)\le A$, and
apply Lemma~\ref{lem:refine} with $s'=2^{-J}s$. By \eqref{eq:floor}, the second term in the parenthesis
in \eqref{eq:gain} is at most half of the first one, and we find that
\[
 Z_{s'}\ge Z_s+\frac{Z_s^2}{4c_2 A^9}.
\]
It is convenient to rephrase this inequality in terms of the reciprocals of $Z_s$ and $Z_{s'}$.
Since $Z_s\le 3^d A^3$ by \eqref{eq:bounds}, we obtain
\begin{equation}\label{eq:reciprocal}
 \frac1{Z_s}-\frac1{Z_{2^{-J}s}}
 \ge\frac1{4c_2 A^9+Z_s}\ge c\,A^{-9}.
\end{equation}

We then sum the left member of \eqref{eq:reciprocal} over all powers $s$ of $2$ between $2^J$ and
$N/256$, regardless of whether $s^{d/3}\pi(s)\le A$ or not. By \eqref{eq:bounds}, all summands are
non-negative. The sum is telescoping, and after cancellation there remain at most $J$ positive terms,
each of them being at most $c\,J^{d+1}$ by \eqref{eq:floor}. By \eqref{eq:reciprocal}, there are thus
at most $c\,A^9 J^{d+2}$ powers $s$ of $2$ between $2^J$ and $N/256$ such that $s^{d/3}\pi(s)\le A$. On
the other hand, at most $J+8$ powers of $2$ between $1$ and $N$ do not lie between $2^J$ and $N/256$.
We have thus bounded the cardinality of the finite subset under consideration by
$c\,A^9(\log(2A))^{d+2}$, with a constant $c$ that does not depend on this subset. The claim
\eqref{eq:scales} follows.

We can now conclude the proof of Theorem~\ref{thm:divergence}. For $l\ge 1$ integer, we choose $k\ge
0$ such that $l\le 2^k<2l$. Since $\pi(\cdot)$ is non-increasing, one has $2^{kd/3}\pi(2^k)\le
2^{d/3}n^{d/3}\pi(l)$. If \eqref{eq:0.13} did not hold, the right member would remain bounded along
some sequence of integers $n$ tending to infinity, and the set in \eqref{eq:scales} would be infinite
for some $A\ge 1$. This contradicts \eqref{eq:scales} and proves \eqref{eq:0.13}.

Next, fix $0<\alpha<1/9$. We claim that, as $m\to\infty$, for all but $o(m)$ of the
indices $1\le k\le m$, one has
\begin{equation}\label{eq:logbound}
 \pi(l)\ge l^{-d/3}(\log l)^\alpha
 \quad\hbox{for all integers $2^{k-1}<l\le 2^k$}.
\end{equation}
To see this, we consider $1\le k\le m$ such that the inequality in \eqref{eq:logbound} fails for
some integer $2^{k-1}<l\le 2^k$. Since $2^k<2l$ and $\pi(\cdot)$ is non-increasing, one has
\[
 2^{kd/3}\pi(2^k)\le (2n)^{d/3}\pi(l)\le 4m^\alpha.
\]
By \eqref{eq:scales} with $A=4m^\alpha$, the number of such indices $k$ is at most
$c\,m^{9\alpha}(\log(2m))^{d+2}$, and this quantity is $o(m)$, because $9\alpha<1$. This proves our claim.
In addition, the sum of $1/l$ over the integers $2^{k-1}<l\le 2^k$ is at most one for each $k\ge 1$.
It follows that the inequality in \eqref{eq:logbound} holds on a set of integers $l$ of logarithmic
density one, and completes the proof of Theorem~\ref{thm:divergence}.
\end{proof}


\end{document}